\documentclass[11pt,amsfonts]{article}

\usepackage[colorlinks=true, citecolor=red, linkcolor=blue]{hyperref}
\usepackage[utf8]{inputenc}
\usepackage[T1]{fontenc} 
\usepackage{tikz}
\usepackage[english]{babel} 
\usepackage{mathrsfs}
\usepackage{amssymb}
\usepackage[cmex10]{amsmath}
\usepackage{amsthm}
\usepackage{wrapfig}
\usepackage{latexsym}
\usepackage{amsfonts}
\usepackage{color}
\usepackage[font=small, labelfont=bf]{caption}
\usepackage{hyperref} 
\usepackage{enumitem}
\usepackage{ctable}
\usepackage{floatrow}
\usepackage{verbatim}
\usepackage{epstopdf}
\usepackage{float}
\usepackage{appendix}

\usepackage[top=2cm , bottom=2cm , left=2.5cm ,right=2.5cm ]{geometry}

\usepackage{dsfont}
\usepackage{amsmath, amssymb}

\usepackage{cases}

\theoremstyle{plain}
\newtheorem{definition}{Definition}
\newtheorem{theorem}{Theorem}

\newtheorem{proposition}{Proposition}

\newtheorem{remark}{Remark}
\definecolor{assumplabelcolor}{RGB}{0,150,0}

\newtheoremstyle{assumpstyle}
  {3pt}{3pt}{\itshape}{}{\bfseries}{.}{0.5em}
  {\thmname{#1}~{\color{assumplabelcolor}\thmnote{#3}}}

\theoremstyle{assumpstyle}
\newtheorem{assumptionmanual}{Assumption}
\newenvironment{assumption}[1]
  {\renewcommand\theassumptionmanual{#1}\assumptionmanual[#1]}
  {\endassumptionmanual}

\newlist{assumpdesc}{description}{1}
\setlist[assumpdesc]{labelwidth=1cm, leftmargin=!, labelindent=0cm}

\newcommand{\assumptionitem}[2]{%
  \item[\textbf{(#1)}]\label{#2}%
}

\numberwithin{equation}{section}
\numberwithin{theorem}{section}
\numberwithin{proposition}{section}
\numberwithin{definition}{section}
\numberwithin{remark}{section}
\numberwithin{corollary}{section}
\numberwithin{lemma}{section}

\usepackage{graphicx}

\makeatletter
\newcommand*\bigcdot{\mathpalette\bigcdot@{.5}}
\newcommand*\bigcdot@[2]{\mathbin{\vcenter{\hbox{\scalebox{#2}{$\m@th#1\bullet$}}}}}
\makeatother
\begin{document} 
	\begin{center}
        {\Large \textbf{Approximate Nash Equilibria in Stochastic Differential Games with Mean-Field Interaction and Reflected Dynamics}} \\[0pt]
		~\\[0pt]  Ayoub Laayoun, Badr Missaoui 
        \renewcommand{\thefootnote}{}
        
        \footnotetext{Mohammed VI Polytechnic University, Rabat, Morocco.}
        \footnotetext{E-mails: \text{ayoub.laayoun@um6p.ma, badr.missaoui@um6p.ma}}
        	\renewcommand{\thefootnote}{\arabic{footnote}}
	\end{center}
    
\begin{abstract}
We study a class of symmetric nonzero-sum stochastic differential games with reflected dynamics and mean-field interactions. The state process of each player is constrained to remain within a prescribed domain $D \subset \mathbb{R}^d$ by means of a reflection mechanism. Assuming the existence of a Lipschitz continuous Markovian mean field game equilibrium, we construct an approximate Nash equilibrium for the corresponding finite $N$-player game. Our analysis allows the drift and volatility coefficients to depend on both the control and the mean-field term in a multidimensional setting. Finally, we establish the convergence rate
$$
\mathcal{O}\left(
N^{-\min\left(\frac14,\frac1d\right)}
(\log N)^{\mathbf{\frac{1}{2}}\mathbf{1}_{\{d=4\}}}
\right)
$$
for the approximation error of the associated Nash equilibrium.
\end{abstract}
\section{Introduction}
In a symmetric nonzero-sum stochastic differential game with $N$ players, where each player interacts with the others through the empirical distribution of their states, computing a Nash equilibrium becomes intractable when $N$ is large, even numerically, due to the curse of dimensionality.
To address this issue, the theory of mean field games (MFGs), introduced in \cite{malhame, lasry3, lasry2, LasryP}, provides an effective framework for studying approximate Nash equilibria. The main idea is to consider the limit as $N \to \infty$, where the influence of any individual player becomes negligible and the interactions are captured by the distribution of a representative player.
More precisely, one approximates the empirical distribution of the system by a deterministic measure-valued flow and studies the optimization problem of a representative agent who takes this distribution as given. The analysis then reduces to solving a fixed-point problem: finding a measure-valued process that coincides with the distribution of the representative player under the optimal strategy.
This limiting problem makes it possible to construct approximate Nash equilibria for the original $N$-player game; see, for example, \cite{Carmona-Delarue, Koloko, Cohen, Carmona-Lacker, malhame, Luca}.

In this paper, we consider a symmetric nonzero-sum stochastic differential game with $N$ players, in which the state dynamics of each player are governed by a reflected stochastic differential equation (SDE). The reflection mechanism constrains the state process to remain inside a given domain $D$.\\
MFGs with reflected dynamics have been studied in several works, including \cite{laayoun-Multi, MFG_R_j, Cohen, jarni-1D}. In particular, in \cite{Cohen}, the authors investigated applications to queueing systems, proving the existence of a MFG solution and constructing approximate Nash equilibria for an $N$-server queuing model. Their analysis was carried out under the assumptions that the volatility is nondegenerate, independent of both the mean field term and the control variable, and that the state space is one-dimensional.\\
In the present work, we consider a more general framework in which the volatility depends on both the mean field and the control variables, while the state process takes values in $\mathbb{R}^d$. Our objective is to construct approximate Nash equilibria for the corresponding finite $N$-player game. To achieve this, we assume that the MFG admits a Markovian equilibrium of the form $\alpha(t,X_t),$ which is Lipschitz continuous with respect to the state variable $x$.
Under these assumptions, we prove that the associated approximate Nash equilibrium satisfies the convergence rate
$$
\mathcal{O}\left(
N^{-\min\left(\frac14,\frac{1}{d}\right)}
(\log N)^{\mathbf{\frac{1}{2}}\mathbf{1}_{\{d=4\}}}
\right).
$$

The remainder of the paper is organized as follows. In Section~2, we introduce the $N$-player game and the associated MFG formulation, together with the assumptions imposed on the initial data and the model coefficients. Section~3 is devoted to the statement and proof of the main result, showing that, under suitable assumptions, a Markovian MFG solution gives rise to an approximate Nash equilibrium for the $N$-player game when $N$  is sufficiently large.
\section{Mathematical Framework and Preliminaries}
In the MFG framework, two fundamental concepts arise. The first is the representative agent problem, which describes the limiting model as the number of players tends to infinity. The second is the symmetric nonzero-sum stochastic differential game with $N$ players, where each player interacts with the others through the empirical distribution of their states.
The connection between these two formulations is established through the construction of approximate Nash equilibria for the finite $N$-player game based on the solution of the limiting MFG problem.\\
In this section, we introduce these two models together with the assumptions and notation used throughout the paper.
\subsection{The Representative Agent and Mean Field Game}
We begin by describing the strong formulation of the representative agent problem. Let $(\Omega, \mathcal{F}, (\mathcal{F}_t)_{t \in [0, T]}, \mathbb{P})$ be a filtered probability space supporting a $d_W$-dimensional $(\mathcal{F}_t)_{t \in [0, T]}$-Brownian motion $W$, and let $\xi$ be an $\mathcal{F}_0$-measurable $\mathbb{R}^d$-valued random variable with distribution $\lambda$. The filtration $(\mathcal{F}_t)_{t \in [0, T]}$ is the usual augmentation of the filtration generated by $\xi$ and $W$, that is, the right-continuous completion of $(\sigma(\xi, W_s : s \le t))_{t \in [0, T]}$.

Let $A\subset\mathbb{R}^m$ be a compact set. An $A$-valued
process $\alpha$ is called an admissible control if it is
$(\mathcal{F}_t)_{t\in[0,T]}$-predictable. The set of all
admissible controls is denoted by $\mathcal{A}$.

Let $\alpha \in \mathcal{A}$ be a given control, let $\mu = (\mu_t)_{t \in [0, T]}$ be a given flow of probability measures on $\mathbb{R}^d$, and Let $D\subset\mathbb{R}^d$ be an open convex set with nonempty interior. Denote by $(X,K)$ the unique strong solution of the corresponding reflected SDE
$$
\begin{cases}
\mathrm{d}X_t + \mathrm{d}K_t = b(t, X_t, \mu_t, \alpha_t)\, \mathrm{d}t
+ \sigma(t, X_t, \mu_t, \alpha_t)\, \mathrm{d}W_t, \\[0.5ex]
X_0 = \xi, \quad X_t \in \overline{D} \ \text{a.s.}, \\[0.5ex]
K_t = \displaystyle\int_0^t \eta(X_s)\, \mathrm{d}|K|_s, \quad
|K|_t = \displaystyle\int_0^t \mathbf{1}_{\{X_s \in \partial D\}}\, \mathrm{d}|K|_s < \infty.
\end{cases}
$$
The performance of a control $\alpha \in \mathcal{A}$ is defined by
$$
J(\alpha) = \mathbb{E} \left[
\int_0^T f(t, X_t, \mu_t, \alpha_t)\, \mathrm{d}t
+ \int_0^T \langle h_t,\mathrm dK_t\rangle
+ g(X_T, \mu_T)
\right].
$$
The objective is to minimize this cost over all admissible controls
$$
\inf_{\alpha \in \mathcal{A}} J(\alpha).
$$
\begin{definition}
Let $(\mu_t)_{t \in [0,T]}$ be a given flow of probability measures on $\mathbb{R}^d$. 
An admissible control $\hat{\alpha} \in \mathcal{A}$ is called a solution of the representative agent problem associated with $\mu$ if it is optimal, that is,
$$
\hat{\alpha} \in \arg\min_{\alpha \in \mathcal{A}} J(\alpha),
$$
and if the corresponding state process $(X,K)$ solves the associated reflected stochastic differential equation. 
In addition, if the following is satisfied:
$$
\mu_t = \mathrm{Law}(X_t), \quad \text{for all } t \in [0,T],
$$
then $\mu$ is called a MFG solution.

The control $\hat{\alpha}$ is said to be Markovian if there exists a measurable function $\hat{\alpha} : [0,T] \times \mathbb{R}^d \times \mathcal{P}(\mathbb{R}^d) \to A$ such that
$$
\hat{\alpha}_t = \hat{\alpha}(t, X_t, \mu_t), \quad \text{for all } t \in [0,T].
$$
\end{definition}
In order to guarantee that the representative agent problem is well-defined, we impose the following assumptions.
\begin{assumption}{\textbf{(A)}}
\label{ass:A}
\begin{assumpdesc}
\assumptionitem{A.1}{A.1}
\label{A.1}
The process $h=(h_t)_{t\in[0,T]}$ is adapted, has continuous
sample paths of finite variation almost surely, and satisfies
\begin{equation}\label{condonh}
\mathbb{E}\left[
h_T|^2
+\operatorname{Var}_{[0,T]}(h)^2
\right]<\infty,
\end{equation}
where $\operatorname{Var}_{[0,T]}(h)$ denotes the total variation
of $h$ on $[0,T]$.
\assumptionitem{A.2}{A.2}
\label{A.2}
There exists constants $C_1, C_2 > 0$ such that, for all $t \in [0, T]$, $x, y \in \mathbb{R}^d$, $\mu, \nu \in \mathcal{P}_2(\mathbb{R}^d)$, and $\alpha, \beta \in A$
\begin{equation*}
|b(t, x, \mu, \alpha) - b(t, y, \nu, \beta)| + |\sigma(t, x, \mu, \alpha) - \sigma(t, y, \nu, \beta)| 
\leq C_1\Big( |x - y| + W_{\mathbb{R}^{d},2}(\mu, \nu)+ |\alpha-\beta| \Big),
\end{equation*}
\begin{equation*}
|b(t, x, \mu, \alpha)| \leq C_2\Big(1+|x|+\Big(\int_{\mathbb{R}^d} |z|^2 \mu(\mathrm{d}z)\Big)^{1/2}\Big),
\end{equation*}
and
\begin{equation*}
 |\sigma\sigma^\top(t, x, \mu, \alpha)| \leq C_2\Big(1+|x|^2+\int_{\mathbb{R}^d} |z|^2 \mu(\mathrm{d}z)\Big).
\end{equation*}
Here, $\sigma^\top$ denotes the transpose of $\sigma$.
\assumptionitem{A.3}{A.3}
\label{A.3}
There exists strictly positive constants $C_3$ and $C_4$ such that, for all $(t, x,y, \mu, \nu, \alpha)$,
\begin{equation*}
|f(t, x, \mu, \alpha) - f(t, y, \nu, \alpha)| + |g(x, \mu) - g( y, \nu)| 
\leq C_3\Big( |x - y| + W_{\mathbb{R}^{d},2}(\mu, \nu) \Big),
\end{equation*}
\begin{equation*}
|g(x, \mu)| \leq C_4 \left( 1 + |x|^2 + \int_{\mathbb{R}^d} |z|^2 \mu(\mathrm{d}z) \right),
\end{equation*}
and
\begin{equation*}
|f(t, x, \mu, \alpha)| \leq C_4 \left( 1 + |x|^2 + \int_{\mathbb{R}^d} |z|^2 \mu(\mathrm{d}z) \right).
\end{equation*}
\assumptionitem{A.4}{A.4}
\label{A.4}
The initial law $\lambda$ belongs to $\mathcal{P}_{q'}(\bar{D})$ for some $q' > 4$. 
\end{assumpdesc}
\end{assumption}
Throughout this paper, $C$ denotes a generic positive constant whose value may change from line to line.
\begin{proposition}\label{MFGM}
Let $\mu$ be a MFG solution. Then $\mu$ admits a finite $q'$-moment. 
\end{proposition}
\begin{proof}
By definition, $\mu$ is a MFG solution, that is, $\mu = \mathrm{Law}(\hat{X})$, where $\hat{X}$ satisfies
$$
\mathrm{d}\hat{X}_t + \mathrm{d}\hat{K}_t 
= b(t, \hat{X}_t, \mu_t, \hat{\alpha}_t)\, \mathrm{d}t
+ \sigma(t, \hat{X}_t, \mu_t, \hat{\alpha}_t)\, \mathrm{d}W_t,
$$
with $\mathrm{Law}(\hat{X}_0)=\lambda$, and $\hat{\alpha} \in \arg\min_{\alpha \in \mathcal{A}} J(\alpha)$.\\
Applying Proposition \ref{estimate for SP} to
$$
Y_s = \int_{0}^{s} b(t, \hat{X}_t, \mu_t, \hat{\alpha}_t)\, \mathrm{d}t
+ \int_{0}^{s} \sigma(t, \hat{X}_t, \mu_t, \hat{\alpha}_t)\, \mathrm{d}W_t,
\quad \text{and} \quad \tilde{Y}=\hat{X}_0,
$$
and for $p$ such that $2p \leq q'$, we obtain
\begin{align*}
\mathbb{E}\left[\sup_{0 \leq t \leq T} |\hat{X}_t-\hat{X}_0|^{2p}\right]
&\leq C\,\mathbb{E}\left[ \int_{0}^{T} |b(t, \hat{X}_t, \mu_t, \hat{\alpha}_t)|^{2p}\, \mathrm{d}t
+ \int_{0}^{T} |\sigma \sigma^\top (t, \hat{X}_t, \mu_t, \hat{\alpha}_t)|^{p}\, \mathrm{d}t \right] \\
&\leq C\left(1 + \int_{0}^{T} \mathbb{E}\left[\sup_{0 \leq s \leq t} |\hat{X}_s|^{2p}\right] \mathrm{d}t \right)\\
&\leq  C_p\left(1+ \mathbb{E}[|\hat{X}_0|^{2p}] + \int_{0}^{T} \mathbb{E}\left[\sup_{0 \leq s \leq t} |\hat{X}_s-\hat{X}_0|^{2p}\right] \mathrm{d}t \right)
\end{align*}
We apply the Gronwall’s lemma, we obtain
$$
\mathbb{E}\left[\sup_{0 \leq t \leq T} |\hat{X}_t|^{2p}\right]
\leq C_p \left(1 + \mathbb{E}[|\hat{X}_0|^{2p}]\right).
$$
This implies that $\hat{X}$ has a finite $q'$-moment, and therefore $\mu = \mathrm{Law}(\hat{X})$ also has a finite $q'$-moment.
\end{proof}
\subsection{The Symmetric $N$-Player Games with Mean-Field Interactions}
Using the MFG approach, we aim to obtain information about the Nash equilibria of finite-player games. In particular, we construct an approximate Nash equilibrium for the following symmetric game. For each $N \ge 1$, consider the following $N$-player game.\\
Let $(\Omega, \mathcal{F}, (\mathcal{F}_t)_{t \in [0, T]}, \mathbb{P})$ be a filtered probability space supporting independent $d_W$-dimensional $(\mathcal{F}_t)$-Brownian motions $W^1, \dots, W^N$, together with i.i.d.\ $\mathcal{F}_0$-measurable $\mathbb{R}^d$-valued random variables $\xi^1, \dots, \xi^N$ with common law $\lambda$.
Assume that the filtration $(\mathcal{F}_t)_{t \in [0, T]}$ is the usual augmentation of the filtration generated by the initial conditions and the Brownian motions, namely the right-continuous completion of
\begin{equation*}
\left(
\sigma\bigl(\xi^1, \dots, \xi^N, W^1_s, \dots, W^N_s : s \le t\bigr)
\right)_{t \in [0, T]}.
\end{equation*}
For a given strategy profile $\alpha^N:=(\alpha^1,\dots,\alpha^N) \in \mathcal{A}^N$, let $(X^{i,N},K^{i,N}):=(X^{i,N}(\alpha^N), K^{i,N}(\alpha^N))$, for $i=1,\dots,N$, denote the unique strong solution of the reflected SDE associated with player $i$
\begin{equation}\label{eq1}
\begin{cases}
\mathrm{d}X^{i,N}_t + \mathrm{d}K^{i,N}_t
=
b\bigl(t,X^{i,N}_t,\mu^N_t,\alpha^i_t\bigr)\,\mathrm{d}t
+
\sigma\bigl(t,X^{i,N}_t,\mu^N_t,\alpha^i_t\bigr)\,\mathrm{d}W^i_t,
\\[0.5ex]
X^{i,N}_0=\xi^i,
\qquad
X^{i,N}_t \in \overline{D}
\quad \text{a.s.},
\\[0.5ex]
K^{i,N}_t
=
\displaystyle\int_0^t \eta(X^{i,N}_s)\,\mathrm{d}|K^{i,N}|_s,
\qquad
|K^{i,N}|_t
=
\displaystyle\int_0^t
\mathbf{1}_{\{X^{i,N}_s \in \partial D\}}
\,\mathrm{d}|K^{i,N}|_s
<
\infty,
\end{cases}
\end{equation}
where
$$
\mu^N_t
=
\frac1N \sum_{j=1}^N \delta_{X^{j,N}_t}
$$
denotes the empirical distribution of the players' states at time $t$.\\
For each player $i=1,\dots,N$, the objective is to minimize the cost functional
$$
J^{i,N}(\alpha^N)
=
\mathbb{E}\left[
\int_0^T
f\bigl(t,X^{i,N}_t,\mu^N_t,\alpha^i_t\bigr)\,\mathrm{d}t
+
\int_0^T \langle h_t,\mathrm{d}K^{i,N}_t\rangle
+
g\bigl(X^{i,N}_T,\mu^N_T\bigr)
\right].
$$
Hence, each player seeks an admissible control minimizing its own cost, given the strategies of the other players.

As mentioned above, our goal is to construct an approximate Nash equilibrium for the game introduced previously. We therefore introduce the notion of an $\varepsilon$-Nash equilibrium.
\begin{definition}
Let $\varepsilon \ge 0$. A strategy profile $\boldsymbol{\alpha}^{*, N} = (\alpha^{*,1}, \dots, \alpha^{*,N}) \in \mathcal{A}^N$
is called an \emph{$\varepsilon$-Nash equilibrium} if, for every player $i \in \{1,\dots,N\}$ and every admissible control $\alpha^i \in \mathcal{A}$,
$$
J^{i, N}(\boldsymbol{\alpha}^{*, N})
\le
J^{i, N}(\boldsymbol{\alpha}^{*-i}, \alpha^i) + \varepsilon,
$$
where $(\boldsymbol{\alpha}^{*-i}, \alpha^i)$ denotes the strategy profile obtained by replacing the strategy of player $i$ by $\alpha^i$, while keeping the strategies of all other players unchanged.
\end{definition}
\begin{proposition}
There exists a constant $C>0$ such that, for every strategy $\alpha^N \in \mathcal{A}^N$,
\begin{equation}\label{estimate-bound}
\sup_{0 \leq t \leq T} \mathbb{E}\big[|X^{i,N}_t|^2\big] \leq C
\end{equation}
where $X^{i,N}$ denotes the solution to \eqref{eq1} corresponding to the strategy $\alpha^N$.
\end{proposition}
\begin{proof}
Adapting the arguments used in the proof of Proposition \ref{MFGM} to the present setting, we obtain
$$
\mathbb{E}\big[|X^{i,N}_t |^2\big]
\leq
\mathbb{E}\big[|\xi^i|^2\big]
+ C \int_{0}^{t}
\left(
1 + \mathbb{E}\big[|X^{i,N}_s|^2\big]
+ \frac{1}{N} \sum_{j=1}^{N} \mathbb{E}\big[|X^{j,N}_s|^2\big]
\right)\mathrm{d}s.
$$
Averaging over $i$, we also have
$$
\frac{1}{N} \sum_{j=1}^{N} \mathbb{E}\big[|X^{j,N}_t|^2\big]
\leq
\left(\int_{\mathbb{R}^{d}}^{} |x|^{q'}\lambda(\mathrm{d}x)\right)^{2/q'}
+ C \int_{0}^{t}
\left(
1 + \frac{2}{N} \sum_{j=1}^{N} \mathbb{E}\big[|X^{j,N}_s|^2\big]
\right)\mathrm{d}s.
$$
Combining the two inequalities yields
$$
\mathbb{E}\big[|X^{i,N}_t|^2\big]
+ \frac{1}{N} \sum_{j=1}^{N} \mathbb{E}\big[|X^{j,N}_t|^2\big]
\leq
2\left(\int_{\mathbb{R}^{d}}^{} |x|^{q'}\lambda(\mathrm{d}x)\right)^{2/q'}
+ 6C \int_{0}^{t}
\left(
1 + \mathbb{E}\big[|X^{i,N}_s|^2\big]
+ \frac{1}{N} \sum_{j=1}^{N} \mathbb{E}\big[|X^{j,N}_s|^2\big]
\right)\mathrm{d}s.
$$
An application of Gronwall’s lemma then yields the desired estimate \eqref{estimate-bound}.
\end{proof}
\section{Approximate Nash Equilibria under a Markovian Representative Agent Equilibrium}
In this section, we assume that the representative agent admits a Markovian equilibrium of the form $\alpha_t^* = \alpha^*(t, X_t^*)$. We then consider the corresponding $N$-player game in which each player adopts this feedback strategy, that is,
$$
\boldsymbol{\alpha}^{N, *} = \bigl(\alpha^*(t, X^{1,N,*}_t), \dots, \alpha^*(t, X^{N,N,*}_t)\bigr).
$$

For this system, the state processes $(X^{i,N,*}, K^{i,N,*})$, $i=1,\dots,N$, satisfy
\begin{equation}\label{state-equilibruim}
\begin{cases}
\mathrm{d}X^{i,N,*}_t + \mathrm{d}K^{i,N,*}_t
=
b\bigl(t, X^{i,N,*}_t, \mu^N_t, \alpha^*(t, X^{i,N,*}_t)\bigr)\,\mathrm{d}t
+
\sigma\bigl(t, X^{i,N,*}_t, \mu^N_t, \alpha^*(t, X^{i,N,*}_t)\bigr)\,\mathrm{d}W^i_t,
\\[0.5ex]
X^{i,N,*}_0=\xi^i,
\qquad
X^{i,N,*}_t \in \overline{D} \quad \text{a.s.},
\\[0.5ex]
K^{i,N,*}_t
=
\displaystyle\int_0^t \eta(X^{i,N,*}_s)\,\mathrm{d}|K^{i,N,*}|_s,
\qquad
|K^{i,N,*}|_t
=
\displaystyle\int_0^t
\mathbf{1}_{\{X^{i,N,*}_s \in \partial D\}}
\,\mathrm{d}|K^{i,N,*}|_s
< \infty,
\end{cases}
\end{equation}
where
$$
\mu^N_t = \frac{1}{N}\sum_{j=1}^N \delta_{X^{j,N,*}_t}.
$$
Our construction of approximate Nash equilibria relies on the following assumption.
\begin{assumption}{\textbf{(ML)}}
\label{ass:ML}
We assume that the representative agent admits a Markovian equilibrium of the form
$$
\alpha_t^* = \alpha^*(t,X_t).
$$
Moreover, the feedback map
$$
\alpha^* : [0,T] \times \mathbb{R}^d \to A
$$
is Lipschitz continuous with respect to the state variable $x$. For simplicity, we assume that its Lipschitz constant coincides with that of the coefficients $b$ and $\sigma$.
\end{assumption}
\begin{remark}
When $D=\mathbb{R}^d$ with $d=1$, the reflection term vanishes, that is, $K=0$. In this case, the model reduces to the framework considered in \cite{Fouque}. Moreover, the coefficients introduced in \cite{Fouque} satisfy Assumption \ref{ass:A}, and Assumption \ref{ass:ML} is also fulfilled; see Subsection 5.1 of \cite{Fouque}.
\end{remark}

The main result of this paper is presented in the following theorem.
\begin{theorem}\label{the main result}
The strategy profile $\boldsymbol{\alpha}^{N, *}$ is an $\varepsilon_N$-Nash equilibrium for the above $N$-player game, where
$$
\varepsilon_N = \mathcal{O}\left(
N^{-\min\left(\frac14,\frac{1}{d}\right)}
(\log N)^{\mathbf{\frac{1}{2}}\mathbf{1}_{\{d=4\}}}
\right).
$$
More precisely, for every $N \in \mathbb{N}^*$ and every admissible control $\alpha^1 \in \mathcal{A}$, we have
$$
J^{1,N}(\boldsymbol{\alpha}^*)
\le
J^{1,N}(\boldsymbol{\alpha}^{*,-1}, \alpha^1)
+
\varepsilon_N,
$$
where $(\boldsymbol{\alpha}^{*,-1}, \alpha^1)$ denotes the strategy profile obtained by replacing the strategy of player $1$ with $\alpha^1$, while keeping the strategies of the other players unchanged.
\end{theorem}
\begin{proof}
To begin the proof, we introduce some notations that will be used throughout.\\
For an admissible control $\alpha \in \mathcal{A}$ and a strategy profile $\boldsymbol{\alpha}^N \in \mathcal{A}^N$, define
\begin{equation}\label{eqassociatecost}
\begin{aligned}
J^{N}(\boldsymbol{\alpha}^N)
&=
\mathbb{E}\left[
\int_0^T
f\bigl(t,Y_t^{1,N},\mu_t,\alpha_t^1\bigr)\,\mathrm{d}t
+
\int_0^T \langle h_t, \,\mathrm{d}Z_t^{1,N}\rangle
+
g\bigl(Y_T^{1,N},\mu_T\bigr)
\right],
\\
J(\alpha)
&=
\mathbb{E}\left[
\int_0^T
f\bigl(t,\bar{X}_t^{1,N},\mu_t,\alpha_t\bigr)\,\mathrm{d}t
+
\int_0^T \langle h_t, \,\mathrm{d}\bar{K}_t^{1,N} \rangle
+
g\bigl(\bar{X}_T^{1,N},\mu_T\bigr)
\right].
\end{aligned}
\end{equation}
Here, $(Y^{1,N},Z^{1,N})$ denotes the solution of equation~\eqref{eq1} associated with the strategy profile $\boldsymbol{\alpha}^N$, while $(\bar{X}^{1,N},\bar{K}^{1,N})$ denotes the solution of
$$
\mathrm{d}\bar{X}^{1,N}_t + \mathrm{d}\bar{K}^{1,N}_t
=
b\bigl(t,\bar{X}^{1,N}_t,\mu_t,\alpha_t\bigr)\,\mathrm{d}t
+
\sigma\bigl(t,\bar{X}^{1,N}_t,\mu_t,\alpha_t\bigr)\,\mathrm{d}W^1_t,
$$
note that $(\bar{X}^{i,N}, \bar{K}^{i,N})$ is independent of $N$.\\
Since the game is symmetric, it is sufficient to consider the case where only player $1$ deviates from the equilibrium strategy $\boldsymbol{\alpha}^{N,*}$.\\
To this end, let $(\bar{X}^{i,N,*},\bar{K}^{i,N,*})$ denote the state process associated with the strategy profile $(\boldsymbol{\alpha}^{N,*,-1},\alpha^1)$ and the empirical measure
$$
\bar{\mu}^{N}_t=\frac{1}{N}\sum_{j=1}^{N}\delta_{\bar{X}_t^{j,N,*}},
$$
where player $1$ adopts the admissible control $\alpha^1$, while all the remaining players follow the equilibrium strategy $\alpha^*$.\\
Moreover, let $(X^{i,N},K^{i,N})$ denote the solution of
\begin{equation}\label{eq-stable}
\mathrm{d}X^{i,N}_t + \mathrm{d}K^{i,N}_t
=
b\bigl(t,X^{i,N}_t,\mu_t,\alpha^*(t,X^{i,N}_t)\bigr)\,\mathrm{d}t
+
\sigma\bigl(t,X^{i,N}_t,\mu_t,\alpha^*(t,X^{i,N}_t)\bigr)\,\mathrm{d}W^i_t.
\end{equation}
We divide the proof into the following three steps.\\
\textbf{Step 1 : } We establish the following estimate:
\begin{equation}\label{first-estimate}
\sup_{ 0 \leq t \leq T}\mathbb{E}\left[  W_{2}(\mu^N_t, \mu_t)^2 \right]
+\sup_{ 0 \leq t \leq T} \mathbb{E}\left[ |X^{i, N, *}_t-X^{i, N}_t|^2 \right]
=
\mathcal{O}\left(
N^{-\min\left(\frac12,\frac{2}{d}\right)}
(\log N)^{\mathbf{1}_{\{d=4\}}}
\right).
\end{equation}
Define
$$
M= \int_{0}^{\cdot}
\sigma\bigl(t, X^{i,N,*}_t, \mu^N_t, \alpha^*(t, X^{i,N,*}_t)\bigr)\,\mathrm{d}W^i_t,
$$
$$
\tilde{M}=
\int_{0}^{\cdot}
\sigma\bigl(t,X^{i,N}_t,\mu_t,\alpha^*(t,X^{i,N}_t)\bigr)\,\mathrm{d}W^i_t,
$$
and
$$
V=
\int_{0}^{\cdot}
b\bigl(t, X^{i,N,*}_t, \mu^N_t, \alpha^*(t, X^{i,N,*}_t)\bigr)\,\mathrm{d}t,
$$
$$
\tilde{V}=
\int_{0}^{\cdot}
b\bigl(t,X^{i,N}_t,\mu_t,\alpha^*(t,X^{i,N}_t)\bigr)\,\mathrm{d}t.
$$
Then, by Proposition \ref{estimate for SP}, we obtain
\begin{equation}\label{eq3.1}
\begin{aligned}
&\mathbb{E}\left[\left|X_t^{i,N,*} - X_t^{i,N}\right|^2 \right]\\
&\leq
C\, \mathbb{E}\left[
[M - \tilde{M}]_t
+ |V - \tilde{V}|_t^2
\right]\\
&\leq
C\, \mathbb{E}\Bigg[
\int_{0}^{t}
\Big|
\sigma\bigl(s, X_s^{i,N,*}, \mu_s^N, \alpha^*(s, X_s^{i,N,*})\bigr)
-
\sigma\bigl(s, X_s^{i,N}, \mu_s, \alpha^*(s, X_s^{i,N})\bigr)
\Big|^2 \,\mathrm{d}s\Bigg]
\\
&\qquad+
\mathbb{E}\Bigg[\int_{0}^{t}
\Big|
b\bigl(s, X_s^{i,N,*}, \mu_s^N, \alpha^*(s, X_s^{i,N,*})\bigr)
-
b\bigl(s, X_s^{i,N}, \mu_s, \alpha^*(s, X_s^{i,N})\bigr)
\Big|^2 \,\mathrm{d}s
\Bigg] \\
&\leq
C\, \mathbb{E}\Bigg[
\int_{0}^{t}
\Big(
\left|X_s^{i,N,*} - X_s^{i,N}\right|^2+
W_2(\mu_s^N, \mu_s)^2+\left|
\alpha^*(s, X_s^{i,N,*})-
\alpha^*(s, X_s^{i,N})
\right|^2
\Big)\,\mathrm{d}s
\Bigg] \\
&\leq
C\, \mathbb{E}\Bigg[
\int_{0}^{t}
\Big(
\left|X_s^{i,N,*} - X_s^{i,N}\right|^2+
W_2(\mu_s^N, \mu_s)^2
\Big)\,\mathrm{d}s
\Bigg].
\end{aligned}
\end{equation}
Next, define the empirical measure
$$
\mu_t^{X,N}:= \frac1N \sum_{i=1}^N \delta_{X^{i,N}_t}.
$$
Then
\begin{equation}\label{eq3.2}
\begin{aligned}
\mathbb{E}\left[
W_{2}\left(\mu_t^N, \mu_t^{X,N}\right)^2
\right]
&\leq
\frac{1}{N}
\sum_{i=1}^{N}
\mathbb{E}\left[
\left| X_t^{i,N,*} - X_t^{i,N} \right|^2
\right] \\
&\leq
\frac{C}{N}
\sum_{i=1}^{N}
\mathbb{E}\left[
\int_{0}^{t}
\left(
\left| X_s^{i,N,*} - X_s^{i,N} \right|^2
+
W_2\left(\mu_s^N, \mu_s\right)^2
\right)\mathrm{d}s
\right].
\end{aligned}
\end{equation}
We deduce that
\begin{equation}\label{eq3.3}
\begin{aligned}
&
\mathbb{E}\left[
W_{2}\left(\mu_t^N, \mu_t\right)^2
\right]
+
\dfrac{1}{N}
\sum_{i=1}^{N}
\mathbb{E}\left[
\left|X_t^{i,N,*} - X_t^{i,N}\right|^2
\right]
\\
&\leq
2 \mathbb{E}\left[
W_{2}\left(\mu_t, \mu_t^{X,N}\right)^2
\right]
+
2\mathbb{E}\left[
W_{2}\left(\mu_t^N, \mu_t^{X,N}\right)^2
\right]
\\
&\qquad
+
\dfrac{1}{N}
\sum_{i=1}^{N}
\mathbb{E}\left[
\left|X_t^{i,N,*} - X_t^{i,N}\right|^2
\right]
\\
&\leq
2 \mathbb{E}\left[
W_{2}\left(\mu_t, \mu_t^{X,N}\right)^2
\right]
\\
&\qquad
+3C \int_{0}^{t}
\left( \mathbb{E}\left[W_2\left(\mu_s^N, \mu_s\right)^2\right]+
\dfrac{1}{N}
\sum_{i=1}^{N}
\mathbb{E}\left[\left| X_s^{i,N,*} - X_s^{i,N} \right|^2\right] \right)\mathrm{d}s,
\end{aligned}
\end{equation}
the last inequality holds by \eqref{eq3.1} and \eqref{eq3.2}.\\
Since $X^{i,N}$ satisfies the same state equation as the representative player's state process in \eqref{eq-stable}, and $\alpha^*$ is a Markovian MFG equilibrium that is Lipschitz continuous in $x$, the uniqueness of the strong solution to the reflected SDE yields
\begin{equation*}
\mathcal{L}(X_t^{i,N})=\mu_t,
\qquad \forall\,t\in[0,T].
\end{equation*}
Moreover, Proposition \ref{MFGM} ensures that $\mu_t\in\mathcal{P}_{q'}(\mathbb{R}^d)$. Since the family $\{X_t^{i,N}\}_{i=1}^N$ consists of independent and identically distributed random variables with common law $\mu_t$, Theorem 5.8 in \cite{carmona} implies that
\begin{equation}\label{eq3.4}
\mathbb{E}\left[
W_2\left(\mu_t,\mu_t^{X,N}\right)^2
\right]
=
\mathcal{O}\left(
N^{-\min\left(\frac12,\frac{2}{d}\right)}
(\log N)^{\mathbf{1}_{\{d=4\}}}
\right).
\end{equation}
Therefore, combining \eqref{eq3.3} and \eqref{eq3.4}, and applying Gronwall's lemma, we obtain
\begin{equation}
\mathbb{E}\left[
W_2\left(\mu_t^N,\mu_t\right)^2
\right]
+
\frac{1}{N}
\sum_{i=1}^{N}
\mathbb{E}\left[
\left|X_t^{i,N,*} - X_t^{i,N}\right|^2
\right]
=
\mathcal{O}\left(
N^{-\min\left(\frac12,\frac{2}{d}\right)}
(\log N)^{\mathbf{1}_{\{d=4\}}}
\right).
\end{equation}
Finally, applying Gronwall's lemma once again to \eqref{eq3.1}, we obtain \eqref{first-estimate}.\\
\textbf{Step 2 : } We prove the following estimate:
\begin{multline}\label{second-estimate}
\sup_{0 \leq t \leq T}
\mathbb{E}\left[W_2(\mu_t^N,\bar{\mu}_t^N)^2\right]
+
\mathbb{E}\left[ \sup_{0 \leq t \leq T}|\bar{X}_t^{1,N,*}-\bar{X}_t^{1,N}|^2\right]\\
+
\mathbb{E}\left[\sup_{0 \leq t \leq T}|\bar{K}_t^{1,N,*}-\bar{K}_t^{1,N}|^2\right]
=
\mathcal{O}\left(
N^{-\min\left(\frac12,\frac{2}{d}\right)}
(\log N)^{\mathbf{1}_{\{d=4\}}}
\right).
\end{multline}
We first observe that
\begin{equation}\label{eq3.2.1}
\begin{aligned}
&\mathbb{E}\left[ W_{2}\left(\mu_t^N, \bar{\mu}^N_t\right)^2 \right]
+ \dfrac{1}{N}\sum_{i=2}^{N} \mathbb{E}\left[\left|X_t^{i,N,*}-\bar{X}_t^{i,N,*}\right|^2 \right] \\
&\leq
\dfrac{1}{N} \mathbb{E}\left[\left|X_t^{1,N,*}-\bar{X}_t^{1,N,*}\right|^2 \right]
+ \dfrac{2}{N}\sum_{i=2}^{N} \mathbb{E}\left[\left|X_t^{i,N,*}-\bar{X}_t^{i,N,*}\right|^2 \right] \\
&\leq
\dfrac{1}{N} \mathbb{E}\left[\left|X_t^{1,N,*}-\bar{X}_t^{1,N,*}\right|^2 \right]
+ \dfrac{2C}{N}\sum_{i=2}^{N} \int_{0}^{t}
\left(
\mathbb{E}\left[\left|X_s^{i,N,*}-\bar{X}_s^{i,N,*}\right|^2 \right]
+
\mathbb{E}\left[ W_{2}\left(\mu_s^N, \bar{\mu}^N_s\right)^2 \right]
\right)\mathrm{d}s \\
&\leq
\dfrac{C}{N}
+2C \int_{0}^{t}
\left( \mathbb{E}\left[ W_{2}\left(\mu_s^N, \bar{\mu}^N_s\right)^2 \right]+
\dfrac{1}{N}\sum_{i=2}^{N}\mathbb{E}\left[\left|X_s^{i,N,*}-\bar{X}_s^{i,N,*}\right|^2 \right] \right)\mathrm{d}s.
\end{aligned}
\end{equation}
The second inequality follows from the same argument as in \eqref{eq3.1}, while the third one follows from \eqref{estimate-bound}.\\
Therefore, by applying Gronwall's lemma, we obtain
\begin{equation}\label{eq3.2.2}
\mathbb{E}\left[ W_{2}\left(\mu_t^N, \bar{\mu}^N_t\right)^2 \right]
+ \dfrac{1}{N}\sum_{i=2}^{N} \mathbb{E}\left[\left|X_t^{i,N,*}-\bar{X}_t^{i,N,*}\right|^2 \right]
=
\mathcal{O}(N^{-1}).
\end{equation}
Next, by applying the same argument as in \eqref{eq3.1} to the pairs
$(\bar{X}^{1,N,*}, \bar{K}^{1,N,*})$ and
$(\bar{X}^{1,N}, \bar{K}^{1,N})$, we get
\begin{align*}
\mathbb{E}\left[ \sup_{0 \leq s \leq t}|\bar{X}^{1,N,*}_s-\bar{X}^{1, N}_s|^2 \right]
+&
\mathbb{E}\left[ \sup_{0 \leq s \leq t}|\bar{K}^{1,N,*}_s-\bar{K}^{1, N}_s|^2 \right]\\
\leq&
C\int_{0}^{t}
\left(
\mathbb{E}\left[ |\bar{X}^{1,N,*}_s-\bar{X}^{1, N}_s|^2 \right]
+
\mathbb{E}\left[ W_{2}\!\left(\bar{\mu}_s^N, \mu_s\right)^2 \right]
\right)\mathrm{d}s \\
\leq&
C\int_{0}^{t}
\Bigg(
\mathbb{E}\left[ |\bar{X}^{1,N,*}_s-\bar{X}^{1, N}_s|^2 \right]
+
2\mathbb{E}\left[ W_{2}\left( \bar{\mu}^N_s, \mu_s^N\right)^2 \right]+
2\mathbb{E}\left[ W_{2}\left(\mu_s^N, \mu_s\right)^2 \right]
\Bigg)\mathrm{d}s.
\end{align*}
Finally, combining \eqref{first-estimate} and \eqref{eq3.2.2}, and applying Gronwall's lemma once again, we obtain the desired estimate.

\textbf{Step 3:} We now prove the approximate Nash equilibrium property.\\
We first observe that
\begin{equation}\label{estimate-proof}
\begin{aligned}
J^{1, N}(\alpha^{N,*,-1}, \alpha^1)
&\geq
J(\alpha^1)
-
\left(
\sup_{\alpha \in \mathcal{A}}
\Big|J^{1, N}(\alpha^{N,*,-1},\alpha) - J^N(\alpha^{N,*,-1},\alpha)\Big|
+
\sup_{\alpha \in \mathcal{A}}
\Big| J^N(\alpha^{N,*,-1},\alpha)-J(\alpha)\Big|
\right)
\\
&\geq
J(\alpha^{*})
-
\left(
\sup_{\alpha \in \mathcal{A}}
\Big|J^{1, N}(\alpha^{N,*,-1},\alpha) - J^N(\alpha^{N,*,-1},\alpha)\Big|
+
\sup_{\alpha \in \mathcal{A}}
\Big| J^N(\alpha^{N,*,-1},\alpha)-J(\alpha)\Big|
\right)
\\
&\geq
J^{1,N}(\alpha^{N,*})
-
2\left(
\sup_{\alpha \in \mathcal{A}}
\Big|J^{1, N}(\alpha^{N,*,-1},\alpha) - J^N(\alpha^{N,*,-1},\alpha)\Big|
+
\sup_{\alpha \in \mathcal{A}}
\Big| J^N(\alpha^{N,*,-1},\alpha)-J(\alpha)\Big|
\right).
\end{aligned}
\end{equation}
The first and third inequalities are immediate, while the second follows from the optimality of $\alpha^{*}$.\\
Define
$$
\epsilon_N
:=
2\left(
\sup_{\alpha \in \mathcal{A}}
|J^{1, N}(\alpha^{N,*,-1},\alpha) - J^N(\alpha^{N,*,-1},\alpha)|
+
\sup_{\alpha \in \mathcal{A}}
| J^N(\alpha^{N,*,-1},\alpha)-J(\alpha)|
\right).
$$
Therefore, if $\epsilon_N \to 0$, then the proof of Theorem \ref{the main result} is complete.\\
We now estimate each term separately. First,
\begin{equation}\label{cost-estimate1}
\begin{aligned}
|J^{1, N}(\alpha^{N,*,-1},\alpha) - J^N(\alpha^{N,*,-1},\alpha)|
&\leq
\mathbb{E}\Bigg[
\int_0^T
|f\bigl(t,\bar{X}^{1,N,*}_t,\bar{\mu}^N_t,\alpha_t\bigr)
-
f\bigl(t,\bar{X}^{1,N,*}_t,\mu_t,\alpha_t\bigr)|
\,\mathrm{d}t
\\
&\qquad
+
|g\bigl(\bar{X}^{1,N,*}_T,\bar{\mu}^N_T\bigr)
-
g\bigl(\bar{X}^{1,N,*}_T,\mu_T\bigr)|
\Bigg]
\\
&\leq
C
\sup_{0 \leq t \leq T}
\mathbb{E}\left[
W_{2}(\bar{\mu}^N_t, \mu_t)
\right]
\\
&\leq
C
\sup_{0 \leq t \leq T}
\mathbb{E}\left[
W_{2}(\bar{\mu}^N_t, \mu^{N}_t)
\right]+C
\sup_{0 \leq t \leq T}
\mathbb{E}\left[
W_{2}(\mu^N_t, \mu_t)
\right]\\
&=
\mathcal{O}\left(
N^{-\min\left(\frac14,\frac{1}{d}\right)}
(\log N)^{\mathbf{\frac{1}{2}}\mathbf{1}_{\{d=4\}}}
\right),
\end{aligned}
\end{equation}
where the last estimate follows from \eqref{first-estimate} and \eqref{second-estimate}.\\
Next, for the second term, we have
\begin{equation}\label{cost-estimate2}
\begin{aligned}
|J^{N}(\alpha^{N,*,-1},\alpha) - J(\alpha)|
&\leq
\mathbb{E}\Bigg[
\int_0^T
|f\bigl(t,\bar{X}^{1,N,*}_t,\mu_t,\alpha_t\bigr)
-
f\bigl(t,\bar{X}^{1,N}_t,\mu_t,\alpha_t\bigr)|
\,\mathrm{d}t
\\
&\qquad
+
|g\bigl(\bar{X}^{1,N,*}_T,\mu_T\bigr)
-
g\bigl(\bar{X}^{1,N}_T,\mu_T\bigr)|
\\
&\qquad
+
\left|
\int_0^T
\langle h_t, 
\mathrm{d}\bar{K}^{1,N,*}_t
-
\mathrm{d}\bar{K}^{1,N}_t \rangle
\right|
\Bigg]
\\
&\leq
\mathbb{E}\Bigg[
\int_0^T
|\bar{X}^{1,N,*}_t-\bar{X}^{1,N}_t|
\,\mathrm{d}t
+
|\bar{X}^{1,N,*}_T-\bar{X}^{1,N}_T|
\\
&\qquad
+
|h(T)|
\,|\bar{K}^{1,N,*}_T-\bar{K}^{1,N}_T|
\\
&\qquad
+
\sup_{0\leq t \leq T}
|\bar{K}^{1,N,*}_t-\bar{K}^{1,N}_t|
\,\operatorname{Var}_{[0,T]}(h)
\Bigg]
\\
&\leq
\mathcal{O}\left(
N^{-\min\left(\frac14,\frac{1}{d}\right)}
(\log N)^{\mathbf{\frac{1}{2}}\mathbf{1}_{\{d=4\}}}
\right).
\end{aligned}
\end{equation}
The second inequality follows from the Lipschitz continuity of
$f$ and $g$ in Assumption \textbf{(A.3)}, together with an
integration-by-parts estimate for the reflection-cost term.
The final estimate follows from \eqref{second-estimate}
and \eqref{condonh}.\\
Consequently,
$$
\epsilon_N \to 0,
\qquad \text{and} \qquad
\epsilon_N
=
\mathcal{O}\left(
N^{-\min\left(\frac14,\frac{1}{d}\right)}
(\log N)^{\mathbf{\frac{1}{2}}\mathbf{1}_{\{d=4\}}}
\right).
$$
Therefore, \eqref{estimate-proof} yields the desired result.
\end{proof}
\appendix 
\appendix
\section{Estimates for Reflected SDEs}
To establish the estimates needed for the analysis of reflected SDEs, we first recall the deterministic Skorokhod problem and then introduce its stochastic counterpart. We subsequently state an estimate for solutions of the Skorokhod problem, which will be used to derive the required $L^2$-estimates for reflected processes.
\begin{definition} 
Let $y \in D(\mathbb{R}_+, \mathbb{R}^d)$ and $y_0 \in D$. 
We say that a pair $(x, k) \in D(\mathbb{R}_+, \mathbb{R}^{2d})$ is a solution of the Skorokhod problem associated with $y$ if
\begin{itemize}
\item[(i)] $x_t = y_t + k_t, \quad t \in \mathbb{R}_+,$ 
\item[(ii)] $x_t \in D, \quad t \in \mathbb{R}_+,$
\item[(iii)] $k$ is a function of bounded variation on each finite interval such that $k_0 = 0$ and
\begin{equation*}
k_t = \int_0^t \eta(X_s)\, d|k|_s, \quad
|k|_t = \int_0^t \mathbf{1}_{\{X_s \in \partial D\}}\, d|k|_s < \infty,
\end{equation*}
where $\eta(x)$ denotes the unit outward normal to $\partial D$ at $x \in \partial D$, and $|k|_t$ denotes the total variation of $k$ on $[0,t]$, $t \in \mathbb{R}_+$.
\end{itemize}
\end{definition}
If $D$ is convex and $y$ is continuous, then the Skorokhod problem associated with $y$ has at most one solution (see, for instance, \cite{slimonski1}). \\
We now introduce the Skorokhod problem in the stochastic setting. Let $(\Omega, \mathcal{F}, (\mathcal{F}_t)_{t \ge 0})$ be a filtered probability space satisfying the usual conditions.
\begin{definition}
Let $Y$ be an $(\mathcal{F}_t)$-adapted process such that $Y_0 \in D$. 
We say that a pair $(X, K)$ of $(\mathcal{F}_t)$-adapted processes solves the Skorokhod problem associated with $Y$ if and only if, for every $\omega \in \Omega$, the pair $(X(\omega), K(\omega))$ is a solution of the Skorokhod problem corresponding to $Y(\omega)$.
\end{definition}

\begin{proposition}[Corollary 1 in \cite{slimonski}]\label{estimate for SP}
Assume that $D$ is a convex subset of $\mathbb{R}^{d}$ with nonempty interior, and let $Y$ and $\widetilde{Y}$ be two semimartingales with decompositions given by
\begin{equation*}
Y = M + V, \qquad \tilde{Y} = \tilde{M} + \tilde{V},
\end{equation*}
where $Y_0, \tilde{Y}_0 \in D_0$. Assume that $M$ and $\tilde{M}$ are square-integrable martingales, while $V$ and $\tilde{V}$ are càdlàg adapted finite variation processes such that $|V|$ and $|\tilde{V}|$ are square-integrable.\\
Let $(X, K)$ and $(\tilde{X}, \tilde{K})$ be the solutions of the Skorokhod problems associated with $Y$ and $\tilde{Y}$, respectively. Then for every $p \in \mathbb{N}^*$, there exists a constant $C > 0$ such that for every stopping time $\tau \in [0,T]$,
\begin{align*}
&\mathbb{E}\left(\sup_{0 \le t \le \tau} |X_t - \tilde{X}_t|^{2p} \right)
\le
C\, \mathbb{E}\left(
|X_0 - \tilde{X}_0|^{2p}
+ [M - \tilde{M}]_\tau^{p}
+ |V - \tilde{V}|_\tau^{2p}
\right),\\
&\mathbb{E}\left(\sup_{0 \le t \le \tau} |K_t - \tilde{K}_t|^{2p} \right)
\le
C\, \mathbb{E}\left(
|X_0 - \tilde{X}_0|^{2p}
+ [M - \tilde{M}]_\tau^{p}
+ |V - \tilde{V}|_\tau^{2p}
\right)
\end{align*}
where $[M - \tilde{M}]$ denotes the quadratic variation of the martingale difference $M - \tilde{M}$.
\end{proposition}
\bibliographystyle{abbrv}
\bibliography{Nbiblio}
\end{document}